\documentclass[11pt,a4paper]{article}
\usepackage[T1]{fontenc}
\usepackage{lmodern,amsmath,amssymb,amsthm,mathtools,booktabs,longtable}
\usepackage[margin=27mm]{geometry}
\usepackage{enumitem,tikz,listings}
\usepackage{float}
\usepackage[colorlinks=true,linkcolor=blue,citecolor=blue,urlcolor=blue]{hyperref}
\usetikzlibrary{calc}
\newtheorem{theorem}{Theorem}[section]
\newtheorem{lemma}[theorem]{Lemma}
\newtheorem{proposition}[theorem]{Proposition}
\newtheorem{corollary}[theorem]{Corollary}
\theoremstyle{definition}
\newtheorem{definition}[theorem]{Definition}
\newtheorem{example}[theorem]{Example}
\theoremstyle{remark}
\newtheorem{remark}[theorem]{Remark}
\newcommand{\F}{\mathbb F_2}
\newcommand{\PO}{\mathcal P}
\newcommand{\Ob}{\mathcal O}
\newcommand{\PD}{\operatorname{PD}}

\newcommand{\ee}{\mathbf e}
\newcommand{\test}{\mathsf R}
\DeclareMathOperator{\diag}{diag}
\title{Excluded Minors for Pseudo-Orientable Ribbon Graphs}

\author{Qingying Deng\thanks{Corresponding author. Email: qingying@xtu.edu.cn. ORCID: \href{https://orcid.org/0000-0003-3931-435X}{0000-0003-3931-435X}.}\\
\medskip
School of Mathematics and Computational Science\\
Xiangtan University, P.R. China}

\date{}
\begin{document}
\maketitle
\begin{abstract}
Moffatt conjectured that every minor-closed class of ribbon graphs
can be characterized by finitely many excluded minors. We establish
this for pseudo-orientability and identify seventeen excluded minors
up to ribbon-graph isomorphism. They fall into four partial-dual
orbits. Three have bouquet representatives with three, five, and six
edges.
The fourth is represented by the disjoint union of two one-edge
non-orientable bouquets. We prove that every
excluded minor has at most seven edges. A four-defect flag colouring
of a minimal obstruction produces a directed network whose terminal linkages detect
pseudo-orientability. Splitting at a chosen vertex yields a cut that
decomposes the network into two parts with three inputs and three
outputs each. Each part can be reduced to three vertices while
preserving the required linkages. We use signed double-occurrence
words and a prefix-parity criterion to enumerate and verify the
obstructions within the proven edge bound.
\end{abstract}

\section{Introduction}
The Robertson--Seymour theorem~\cite{RS} implies that every minor-closed
class of finite graphs has a finite excluded-minor characterization.
Moffatt~\cite[Section~1]{Moffatt} proposed an analogous finiteness
statement for classes closed under ribbon-graph minors. His
well-quasi-ordering conjecture~\cite[Conjecture~2.2]{Moffatt}
asserts that all ribbon graphs are well-quasi-ordered by the
ribbon-graph minor relation. It would follow that every class
closed under this relation has a finite excluded-minor
characterization.

Moffatt~\cite{Moffatt} determined the excluded minors for ribbon
graphs representing classical link diagrams. Plane and
projective-plane partial duals, which Moffatt~\cite{MoffattSeparability}
characterized by biseparations, also arise in the study of links in
real projective space. Moffatt and Str\"omberg~\cite[Lemma~13]{MoffattStromberg}
used these partial duals to describe the signed ribbon graphs
representing checkerboard-colourable diagrams of links in
$\mathbb{RP}^{3}$. Moffatt~\cite[Theorem~1.1 and Corollary~2.2]{MoffattLowGenus}
found three excluded minors for the class of ribbon graphs admitting a
partial dual of Euler genus at most one and applied the characterization
to these diagrams.

Gitler, Rodr\'iguez--Mart\'inez and Rodr\'iguez S\'anchez%
~\cite[Theorem~21]{GitlerRodriguezRodriguez} gave an excluded-minor
characterization for admitting a partial dual of Euler genus at most
two under a hypothesis on all partial duals with respect to spanning
quasi-trees. In each resulting bouquet the intersection graph of the
twisted loops and the complement of the intersection graph of the
untwisted loops must both be triangle-free.

The class of pseudo-orientable ribbon graphs introduced by Ding and
Kim~\cite{DK} gives another instance of Moffatt's excluded-minor problem.
It is minor-closed and contains all orientable ribbon graphs as well as
the one-edge twisted bouquet. We establish the finiteness conclusion of
Moffatt's conjecture for this class by proving that every
non-pseudo-orientable ribbon graph has a non-pseudo-orientable ordinary
minor with at most seven edges. We then use this bound to determine the
entire set of excluded minors by exact enumeration.

Theorem~\ref{thm:global-classification} gives four representatives
up to partial duality. Three are bouquets, and the fourth is the
disjoint union of two one-edge twisted bouquets. A ribbon graph is
pseudo-orientable precisely when none of its ordinary minors is
partial-dual equivalent to one of these representatives.
Corollary~\ref{cor:ordinary-classification} expands the four classes
into the seventeen ordinary isomorphism types listed in
Appendix~\ref{app:catalog}.

The quasi-tree $\Delta$-matroid of a ribbon graph provides a related
existence criterion. Ding and Kim~\cite[Theorem~1.1]{DK} prove that its
even lift is ribbon-graphic precisely when the $\Delta$-matroid admits
a pseudo-orientable realization. Deng and Yan~\cite{DY} characterize this
realizability for looped circle graphs by twenty-two excluded toggle
classes. Section~\ref{sec:matrix} relates these results and exhibits
a $\Delta$-matroid realized both by a pseudo-orientable bouquet and by
one of our excluded ribbon-graph minors.

The starting point is a direct certificate criterion. For a signed
double-occurrence word $w=w_1\cdots w_{2n}$ on $[n]$, put
\[
 p_0=0,\qquad p_i=\sum_{j=1}^{i}\ee_{w_j}\in\F^n,
 \qquad D(w)=\{p_i+p_j:0\leq i,j<2n\},
\]
where $\ee_k$ is the $k$th standard basis vector. If $t$ records the twisted
edges, the corresponding bouquet is pseudo-orientable precisely when
$t\in D(w)$ (Theorem~\ref{thm:prefix}). The test uses the cyclic order
of the given bouquet.

Pseudo-orientability and minor minimality are invariant under partial
duality, so the excluded minors can be specified by one representative
per orbit. Minor containment throughout refers to ordinary ribbon-graph
minors, obtained by deletion and contraction with isolated vertices
discarded as needed.
Sections~\ref{sec:medial-flow} and~\ref{sec:global-reduction} prove the
seven-edge reduction using the directed network of a four-defect flag
colouring. The prefix-parity test then narrows the finite search to
bouquets all of whose one-edge deletions are pseudo-orientable.

\section{Definitions and partial-dual transport}\label{sec:prelim}
A ribbon graph is a compact surface with boundary decomposed into vertex
discs and rectangular edge bands. Each band meets the vertex discs in two
disjoint attachment intervals. Graphs are considered up to homeomorphisms
preserving this decomposition. A bouquet has one vertex. A loop in a
bouquet is \emph{untwisted} if its band together with the vertex is an
annulus, and \emph{twisted} if it is a M\"obius band.

A bouquet can be specified by a cyclic double-occurrence word $w$ and a
vector $t\in\F^{E}$: the two occurrences of an edge label specify its
attachment intervals, and $t_e=1$ specifies a twisted band. Write
$B(w,t)$ for this bouquet. The vector $t$ is topological twisting data,
not an additional edge signing used in a link polynomial.

\begin{definition}[Pseudo-orientability \cite{DK}]
A bouquet is pseudo-orientable if two distinct points $P,Q$ in the gaps
between attachment intervals divide its vertex boundary into arcs $S_1,S_2$
such that every untwisted edge has both ends in one arc, and every twisted
edge has one end in each arc. The two arcs form a \emph{certificate}.
A connected ribbon graph is pseudo-orientable if it is a partial dual of
a bouquet admitting a certificate. A possibly disconnected ribbon graph
is pseudo-orientable if every component is pseudo-orientable and at most
one component is non-orientable. Empty graphs and isolated vertex discs
are included.
\end{definition}

The disconnected convention is part of the definition; replacing it by
componentwise pseudo-orientability gives a different class.
Let $\PO$ denote the class just defined.

For $A\subseteq E(G)$, write $G^A$ for the partial dual in the sense of
Chmutov~\cite{Chmutov}. One may construct its vertex discs by taking the
boundary components of the spanning ribbon subgraph with edge set $A$;
the usual arrow presentation reattaches the bands. Its edges retain their
labels, and
\[
 (G^A)^B=G^{A\triangle B}.
\]
Partial duality preserves the number of connected components and
orientability. If $T$ is a spanning tree in a connected ribbon graph,
$G^T$ is a bouquet. Ribbon-graph contraction, including contraction of a
loop, is
\[
 G/e=G^{\{e\}}\setminus e.
\]
A minor is obtained by edge deletion, edge contraction and deletion of
isolated vertices. Thus contraction of an untwisted loop may create
additional vertices or components.

We use the following established facts explicitly. Ding and Kim prove
that $\PO$ is minor-closed \cite[Proposition 3.9]{DK}, and that any
bouquet partial dual of a pseudo-orientable bouquet also has a certificate
\cite[Lemma 3.12]{DK}. Consequently a connected graph belongs to $\PO$
if and only if \emph{any} spanning-tree partial dual has a certificate.
The class $\PO$ is invariant under partial duality, including in the
disconnected convention above.

\begin{definition}
An \emph{excluded minor} for $\PO$ is a ribbon graph outside $\PO$ all of
whose proper minors belong to $\PO$. We discard isolated vertices when
listing excluded minors. Ribbon graphs $G,H$ are \emph{partial-dual
equivalent} if $H\cong G^A$ for some $A\subseteq E(G)$. The
partial-dual orbit of $G$ is the set of ribbon-graph isomorphism types
\[
 \PD(G)=\{G^A:A\subseteq E(G)\}/\cong.
\]
\end{definition}

\begin{lemma}[Transport of minimality]\label{lem:transport}
If $G$ has no isolated vertices, then $G$ is an excluded minor for $\PO$
if and only if $G^A$ is an excluded minor for $\PO$, for any
$A\subseteq E(G)$.
\end{lemma}
\begin{proof}
Non-membership in $\PO$ is partial-dual invariant. For $e\notin A$,
\[
 (G^A)\setminus e=(G\setminus e)^A,
 \qquad (G^A)/e=(G/e)^A.
\]
For $e\in A$, deletion and contraction interchange:
\[
 (G^A)\setminus e=(G/e)^{A\setminus\{e\}},
 \qquad (G^A)/e=(G\setminus e)^{A\setminus\{e\}}.
\]
If every one-edge minor of $G$ belongs to $\PO$, these identities and
partial-dual invariance imply the same statement for $G^A$. Every proper
minor of a graph without isolated vertices starts with an edge operation;
minor closure completes this implication. Apply the same argument to
$(G^A)^A=G$ for the converse.
\end{proof}

\begin{corollary}\label{cor:bouquet}
Every connected excluded minor is partial-dual equivalent to an excluded
bouquet with the same number of edges.
\end{corollary}
\begin{proof}
Take a spanning-tree partial dual and apply Lemma~\ref{lem:transport}.
\end{proof}

\section{Prefix parity and certificates}\label{sec:prefix}
For a nonempty double-occurrence word, use the notation $p_i,D(w)$ from
the introduction. The gap indexed by $i$ lies immediately after $w_i$;
gap $0$ precedes $w_1$. We omit $p_{2n}=p_0$ because these are the same
cyclic gap. For the empty word set $D(\varnothing)=\{0\}$.

\begin{theorem}[Prefix-parity criterion]\label{thm:prefix}
The bouquet $B(w,t)$ is pseudo-orientable if and only if
\begin{equation}\label{eq:prefix}
 t\in D(w).
\end{equation}
For $t\neq0$, a pair $p_i+p_j=t$ specifies two distinct certificate gaps.
For $t=0$, two distinct points in a single gap give a certificate.
\end{theorem}
\begin{proof}
Choose cuts in gaps $i,j$. The $e$th coordinate of $p_i+p_j$ is the parity
of the number of ends of $e$ encountered on the arc between these gaps.
Since an edge has exactly two ends, this coordinate is one precisely when
the cuts separate its two ends. The certificate conditions say exactly
that the separated edges are those with $t_e=1$. This proves
\eqref{eq:prefix} for cuts in distinct gaps. If both cuts lie in the same
gap, the arc between them can contain no edge ends, so all edges are
untwisted; conversely that choice works for every orientable bouquet.
\end{proof}

\begin{corollary}[Recognition with a certificate]\label{cor:recognize}
Pseudo-orientability of a bouquet can be tested by constructing the prefix
vectors and checking whether a previously encountered vector equals
$p_j+t$. A positive answer supplies certificate gaps. A negative
certificate consists of the complete prefix-vector list, whose pairwise
differences omit $t$.
\end{corollary}

The dictionary test uses $O(n)$ operations on $n$-bit vectors. With bit
costs included, it has a polynomial implementation. The elementary
pairwise test uses $O(n^2)$ vector comparisons. These bounds concern a
fixed bouquet representation. For a general graph, first take a
spanning-tree partial dual in each component and apply
Theorem~\ref{thm:prefix}, retaining the global restriction on the number
of non-orientable components.

\begin{lemma}[Deletion-critical vectors]\label{lem:critical}
For a fixed double-occurrence word $w$ on $[n]$ and a vector $t\in\F^n$,
the bouquet $B(w,t)$ is outside $\PO$ and every one-edge deletion belongs
to $\PO$ if and only if
\[
 t\notin D(w),\qquad t+\ee_i\in D(w)\quad(1\leq i\leq n).
\]
\end{lemma}
\begin{proof}
Let $\pi_i$ remove coordinate $i$, and let $w-i$ be obtained by removing
both occurrences of $i$. Projecting the prefix-vector list of $w$
gives precisely the prefix-vector list of $w-i$, with possible
repetitions. Consequently $D(w-i)=\pi_i(D(w))$. If $t\notin D(w)$,
membership of $\pi_i(t)$ in this projection is equivalent to membership
of $t+\ee_i$ in $D(w)$: the only two possible lifts are $t$ and
$t+\ee_i$. Apply Theorem~\ref{thm:prefix} to the original bouquet and
each deletion. The empty deletion when $n=1$ is covered by the
convention $D(\varnothing)=\{0\}$.
\end{proof}

\begin{example}\label{ex:three}
Let $U=B(aabbcc,(1,1,1))$. Each of the three short gaps between the two
consecutive occurrences of $a$, of $b$, and of $c$ would have to contain a
cut. Two cuts cannot meet these three disjoint gaps, so $U\notin\PO$.
In contrast, $B(abccba,(1,1,1))$ has the certificate
$abc\mid cba$.
\end{example}

\section{Flag model and minor operations}\label{sec:flags}
\subsection{Three involutions}
Replace each attachment interval by its two endpoints, called flags.
An $n$-edge ribbon graph without isolated vertices has $4n$ flags and
three fixed-point-free involutions $a,b,c$. The involution $a$ pairs the
two ends of an attachment interval; $b$ pairs flags joined by a long side
of an edge band; and $c$ pairs flags joined along a vertex-boundary gap.
The involutions $a,b$ commute. Each orbit under $\langle a,b\rangle$
has four flags and represents one edge. Vertices are the orbits under
$\langle a,c\rangle$, boundary components are the orbits under
$\langle b,c\rangle$, and connected components are the orbits under
$\langle a,b,c\rangle$. Isolated vertex discs are recorded separately.

For $B(w,t)$, number the flags at occurrence $i$ as $(i,0),(i,1)$,
where $1\leq i\leq2n$. Set
\[
 a(i,0)=(i,1),\qquad c(i,1)=(i+1,0),
\]
with occurrence indices taken cyclically. If $i,j$ are the two
occurrences of $e$, define $b$ by
\[
\begin{array}{c|cc}
 & b(i,0)&b(i,1)\\\hline
 t_e=0 &(j,1)&(j,0)\\
 t_e=1 &(j,0)&(j,1).
\end{array}
\]
These equations, together with the involution condition, specify all
three permutations.

\begin{lemma}[Flag operations]\label{lem:flagops}
Partial duality at $e$ interchanges $a$ and $b$ on its four flags and
leaves $c$ fixed. To delete $e$, remove its four flags and bypass each
removed attachment interval along the vertex boundary: whenever
$c(f)$ is removed, replace it by $c(a(c(f)))$ and repeat until a
surviving flag is reached. A vertex whose flags are all removed becomes
an isolated disc. Contraction is the partial-dual operation followed by
this deletion.
\end{lemma}
\begin{proof}
On the selected band, the boundary of the spanning ribbon subgraph
traverses its long sides in place of its attachment intervals. This
interchanges the two pairings $a,b$, which is the local partial-dual
construction. Removing a band retains each vertex boundary and replaces
each missing interval by the segment that crosses the old interval;
the continuation is exactly the alternating $c,a,c$ path stated above.
The contraction assertion follows from its definition.
\end{proof}

\subsection{The explicit Boolean test}
Define a function $\test$ on finite flag systems, as follows.
\begin{enumerate}[label=\textup{(R\arabic*)}]
\item Determine the connected components and the vertex orbits. In each
edge-bearing component, choose a spanning tree of its abstract graph.
\item Interchange $a,b$ on the flags of the tree edges. The component now
has one vertex. Read its signed double-occurrence word $(w_C,t_C)$ by
traversing that vertex boundary. The band pairing $b$ determines the
twisting vector.
\item Set $\test=1$ if $t_C\in D(w_C)$ for every component and at most one
of the vectors $t_C$ is nonzero. Otherwise set $\test=0$. Isolated discs
make no contribution to these conditions.
\end{enumerate}
All steps involve finite permutations and binary vectors. For a
deterministic implementation, choose the lexicographically first
spanning tree with respect to the edge labels.

\begin{proposition}\label{prop:R}
For the flag system of $G$,
\[
 \test(G)=1\quad\Longleftrightarrow\quad G\in\PO.
\]
In particular, $\test$ is independent of the chosen spanning trees.
\end{proposition}
\begin{proof}
A spanning-tree partial dual is a bouquet in each connected component.
Its certificate test is Theorem~\ref{thm:prefix}. By the bouquet
compatibility result of Ding and Kim recalled in Section~\ref{sec:prelim},
this gives exactly the connected pseudo-orientability predicate.
A component is orientable exactly when every band of its bouquet
partial dual is untwisted. Thus the nonzero-vector restriction is
exactly the disconnected convention in the definition.
\end{proof}

\section{Disconnected obstructions and the first connected obstruction}
\begin{proposition}\label{prop:disconnected}
Up to isomorphism, $N\sqcup N$ is the only disconnected excluded minor
for $\PO$.
\end{proposition}
\begin{proof}
Both copies of $N$ are non-orientable, so their disjoint union is outside
$\PO$. Deleting or contracting either edge leaves at most one
non-orientable component, a one-edge bouquet; hence all proper minors
belong to $\PO$.

Any non-orientable connected ribbon graph has an $N$ minor. To see this,
contract a spanning tree to obtain a non-orientable bouquet and retain a
single twisted edge. Consequently, a graph with two non-orientable
components has an $N\sqcup N$ minor. A disconnected excluded minor of
this kind must equal $N\sqcup N$.

If there are at most one non-orientable component and the graph is
outside $\PO$, one of its components is itself outside $\PO$.
Deleting all other components gives a proper minor outside $\PO$,
contradicting minimality. Isolated discs are similarly superfluous.
\end{proof}

\begin{proposition}\label{prop:U}
The bouquet $U=B(aabbcc,(1,1,1))$ is an excluded minor. Its partial-dual
orbit consists of a single isomorphism type.
\end{proposition}
\begin{proof}
Its non-membership was proved in Example~\ref{ex:three}. Deleting any
edge leaves two non-interlacing twisted loops. Contracting any edge has
the same result up to reversal of the remaining cyclic word: the
contracted edge has adjacent ends and is twisted. The two remaining
loops admit cuts in their two respective short gaps. All these
one-edge minors therefore belong to $\PO$.

Taking the partial dual at a twisted loop with adjacent ends reverses
the complementary interval and keeps that loop twisted. Here the
complementary interval is a sequence of adjacent equal pairs, so the
result is again $U$ after relabelling and reversal. These single-edge
operations generate all partial duals.
\end{proof}

\begin{figure}[ht]
\centering
\begin{tikzpicture}[scale=1.05]
\begin{scope}
\draw (0,0) circle (1.25);
\foreach \a/\lab in {80/a,40/a,-40/b,-80/b,160/c,200/c}{
\fill (\a:1.25) circle(1.4pt);\node at (\a:1.48){$\lab$};}
\draw[red!70!black,dashed,thick] (80:1.25)--(40:1.25);
\draw[red!70!black,dashed,thick] (-40:1.25)--(-80:1.25);
\draw[red!70!black,dashed,thick] (160:1.25)--(200:1.25);
\node at (0,-1.9){$U=B(aabbcc,(1,1,1))$};
\end{scope}
\begin{scope}[xshift=5.3cm]
\foreach \x in {-1,1}{\draw (\x,0) circle(.7);
\fill (\x,.7) circle(1.4pt);\fill (\x,-.7) circle(1.4pt);
\draw[red!70!black,dashed,thick] (\x,.7)--(\x,-.7);}
\node at (0,-1.9){$N\sqcup N$};
\end{scope}
\end{tikzpicture}
\caption{The three-edge connected obstruction and the unique disconnected
obstruction. Dashed chords represent twisted bands.}
\end{figure}
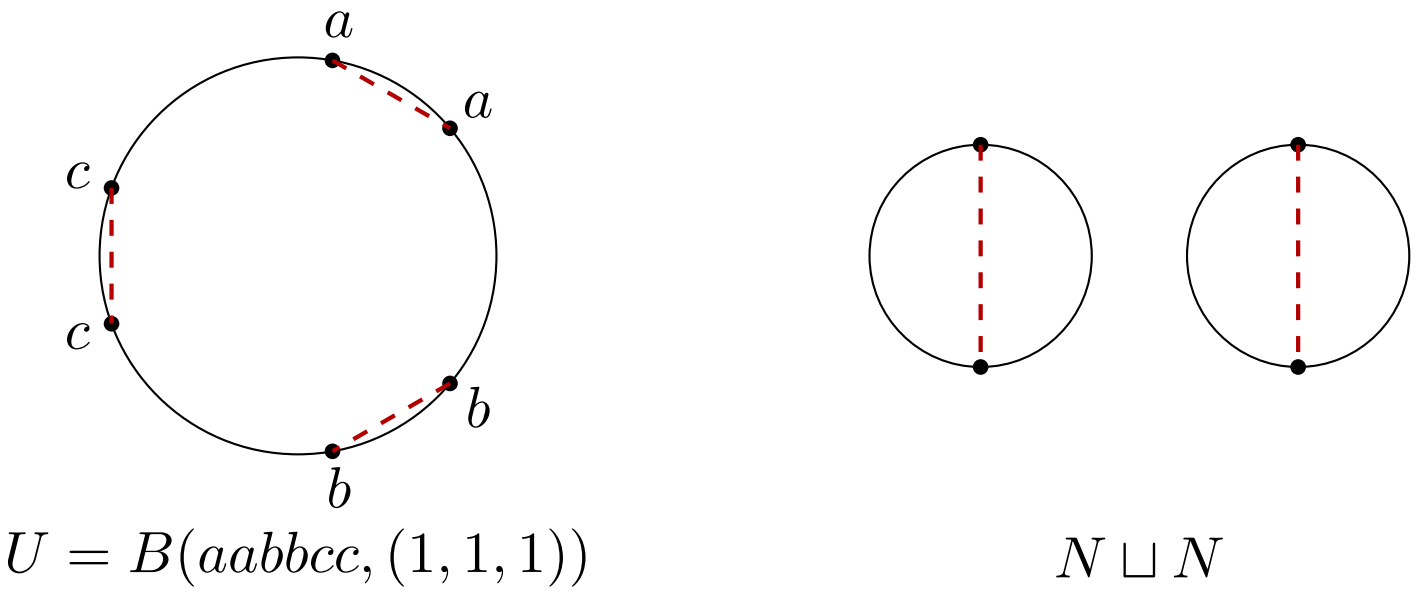

\section{Pseudo-orientable realizations of delta-matroids}
\label{sec:matrix}
For a ribbon graph $G$, let $D(G)=(E(G),\mathcal Q(G))$ be its
$\Delta$-matroid. The feasible sets in $\mathcal Q(G)$ are the edge sets
of the spanning ribbon subgraphs with one boundary component in each
component of $G$. A $\Delta$-matroid is \emph{ribbon-graphic} if it is
isomorphic to $D(G)$ for some $G$. Every ribbon-graphic $\Delta$-matroid
is binary and strong~\cite[Theorem~2.20 and Corollary~2.35]{DK}.

For a strong $\Delta$-matroid $D=(E,\mathcal F)$, its \emph{even lift}
$\widehat D$ has ground set $E\cup\{p\}$ for a new element $p$, and has
feasible sets $\widehat F$ for $F\in\mathcal F$, where
\[
 \widehat F=
 \begin{cases}
 F, & |F|\text{ is even},\\
 F\cup\{p\}, & |F|\text{ is odd}.
 \end{cases}
\]
The lift is an even $\Delta$-matroid~\cite[Definition~2.26 and
Theorem~2.27]{DK}. Ding and Kim~\cite[Theorem~1.1]{DK} prove that
$\widehat{D(G)}$ is ribbon-graphic if and only if $G$ is $2$-isomorphic
to a pseudo-orientable ribbon graph. By the $2$-isomorphism theorem of
Moffatt and Oh~\cite{MoffattOh}, this is equivalent to the existence
of a pseudo-orientable ribbon graph $H$ with $D(H)\cong D(G)$.
For a pseudo-orientable $G$, Ding and Kim realize the lift by an
orientable adjustment $\widehat G$ satisfying
$D(\widehat G)\cong\widehat{D(G)}$~\cite[Proposition~3.13]{DK}.

For a bouquet $B$, its binary intersection matrix $M(B)$ has a diagonal
one at a twisted edge and an off-diagonal one when the ends of two
distinct edges alternate. The feasible sets of $D(B)$ index the
nonsingular principal submatrices of $M(B)$. With $M=M(B)$ and
$t=\diag M$, the even lift is represented over $\F$ by
\[
 L(M)=\begin{pmatrix}M+tt^T&t\\t^T&0\end{pmatrix}.
\]
The new row and column are indexed by $p$~\cite[Propositions~2.21 and
2.32]{DK}. Moffatt~\cite[Theorem~9.1]{MoffattPivots} states an
excluded-minor characterization of even ribbon-graphic $\Delta$-matroids.
For the binary representation above, the test is whether the simple
graph with adjacency matrix $L(M)$ avoids the fifteen excluded
pivot-minors for circle graphs found by Geelen and Oum~\cite{GeelenOum}.

Deng and Yan~\cite[Theorems~4.5 and 5.4, Proposition~5.6]{DY}
give a characterization on the original matrix $M$. Among looped
circle graphs, the property of admitting a pseudo-orientable bouquet
realization is characterized by twenty-two minimal excluded classes
up to toggle equivalence, with one representative on five vertices,
twelve on six and nine on seven. A toggle is a principal pivot
transform on a nonsingular principal submatrix, and a toggle-minor
is obtained by a toggle followed by an induced subgraph. On the
$\Delta$-matroid side these operations correspond to twisting by a
feasible set and deleting elements, respectively. A twist by $X$
replaces every feasible set $F$ by $F\triangle X$. A twist at a removed
element interchanges deletion and contraction, and twists on
surviving elements pass to the minor. Conversely, choose a feasible
set of the original $\Delta$-matroid that survives the deletions and
contractions defining a minor. Twisting by this set turns the
operations on the removed elements into deletions and puts the minor
in normal form with the empty set feasible. Thus, up to twist,
the twenty-two classes are the excluded deletion--contraction minors
within the ribbon-graphic $\Delta$-matroids.

\begin{proposition}\label{prop:matrix}
The three-edge excluded minor $U$ has the same $\Delta$-matroid as
the pseudo-orientable bouquet $V=B(abccba,(1,1,1))$. Their common even
lift is ribbon-graphic.
\end{proposition}
\begin{proof}
Neither bouquet has an interlacing pair of distinct edges, and all
three edges are twisted in each bouquet. Hence both intersection
matrices are $I_3$, so $D(U)=D(V)$. Example~\ref{ex:three} establishes
the pseudo-orientability of $V$, and Proposition~\ref{prop:U} identifies
$U$ as an excluded minor. The matrix $L(I_3)$ is the adjacency matrix
of $K_4$, which is realized by the chord word $12341234$. The common
lift is therefore ribbon-graphic.
\end{proof}

Ding and Kim give a six-edge pair with the same phenomenon
\cite[Example~3.15]{DK}. Proposition~\ref{prop:matrix} shows in addition
that the map $G\mapsto D(G)$ sends an excluded ribbon-graph minor for
pseudo-orientability to a $\Delta$-matroid admitting a
pseudo-orientable realization.

\section{Four defects and directed linkages}\label{sec:medial-flow}
The flag model gives a second reduction that keeps the twisting data of
the medial graph. An edge-colouring of the flags, in this section, means
an assignment of bits to flags such that the two flags in every $a$-pair
and in every $b$-pair have different bits. The name refers to the fact
that the $a,b$-pairs form an alternating square for each ribbon edge.
Such a colouring exists and is unique up to complement on each square.
Call a $c$-pair a \emph{defect} if its flags have the same bit, and let
$d(G)$ be the minimum number of defects. Isolated discs contribute zero.

\begin{lemma}[Defect criterion]\label{lem:defects}
For every ribbon graph $G$, $d(G)$ is even, it is invariant under partial
duality, and $G\in\PO$ if and only if $d(G)\leq2$.
\end{lemma}
\begin{proof}
At each edge square there are two flags of each colour. Thus the number
of $00$ defects equals the number of $11$ defects. Partial duality swaps
$a,b$ on selected squares and leaves all $c$-pairs fixed, so it preserves
the set of permitted colourings and the objective function.

For a bouquet, read the bit on the first flag of each attachment interval
in the cyclic boundary direction. The second flag has the other bit, so
the first-flag bit changes between consecutive attachments exactly at
a defect. The $b$-condition requires the first-flag bits at the two ends
of a band to agree for an untwisted edge and to differ for a twisted edge.
With zero defects these conditions make the bouquet orientable. With two
defects the bits are constant on the two arcs between them and differ
across the arcs. The two defect gaps give a certificate. Conversely a
certificate colours its arcs with opposite bits and gives at most two
defects, including the case when the two cuts are in a single gap.
The result extends to connected graphs by taking a spanning-tree partial
dual. Defect minima add over components and zero defects characterize
orientability, so the same threshold gives the disconnected convention.
\end{proof}

\begin{corollary}[Exactly four defects]\label{cor:four-defects}
Every ordinary excluded minor for $\PO$ has $d(G)=4$.
\end{corollary}
\begin{proof}
The disconnected obstruction $N\sqcup N$ has two defects per component.
For a connected obstruction take an excluded bouquet representative
$B(w,t)$. By Lemma~\ref{lem:critical}, changing just one twist at an edge
$i$ gives a pseudo-orientable bouquet. Start with a colouring of this
bouquet having at most two defects. Complement both flags at exactly
one occurrence of $i$ to obtain a permitted colouring for the original
bouquet. This restores the $b$-conditions for the original twist, keeps
all $a$-conditions and changes at most two $c$-conditions. Hence $d(G)\leq4$.
Lemma~\ref{lem:defects} gives the opposite inequality.
\end{proof}

Fix a permitted colouring with four defects. Make one medial vertex for
each edge square and direct every nondefective $c$-pair from its bit-$0$
flag to its bit-$1$ flag. Replace the two $11$ pairs by four incoming
terminal arcs, one from a new source terminal to each corresponding
bit-$1$ flag. Pair those source terminals according to the original
$11$ pairs. Replace the two $00$ pairs by four outgoing terminal arcs and
pair their sink terminals in the same way. The eight terminals are distinct
even when several attach to one medial vertex. Every internal vertex
has indegree and outdegree two.

\begin{theorem}[Directed linkage criterion]\label{thm:terminal-linkage}
In the network constructed from a four-defect colouring, $d(G)=4$ if
and only if, for every choice of one source from each source pair and
one sink from each sink pair, there are two arc-disjoint directed paths
from the two chosen sources to the two chosen sinks. The bijection of
sources to sinks can vary with the choice. There are sixteen choices,
or eight complementary pairs of equivalent tests.
\end{theorem}
\begin{proof}
Every permitted recolouring complements some set of edge squares. Thus
the defect minimization is a signed cut problem on the medial graph,
with its four defective links negative and the remaining links positive.
Subdividing a negative link into positive, negative, positive links gives
the same minimum: for fixed bits at its two old ends, the least number
of violated links on the subdivided path is zero or one according to
whether the original negative link was satisfied or violated. The
subdivided signed graph has the directed positive network described above,
together with negative links joining each pair of terminals.

For a vertex set $S$ of the subdivided graph, let $p$ and $q$ be the
numbers of positive arcs leaving and entering $S$, and let $k$ be the
number of negative links crossing $S$. Complementing $S$ changes the
defect count by $p+q-k$. Let $A$ be the sources in $S$ and $C$ the sinks
outside $S$, and let $r(A)$ and $r(C)$ be the numbers of their respective
pairs that they meet. Balance at internal vertices gives
$p-q=|A|+|C|-4$. The count of crossed negative pairs then gives
\[
 \frac{k+p-q}{2}=r(A)+r(C)-2.
\]
Therefore the initial four defects are minimum precisely when every
such cut has $p\geq r(A)+r(C)-2$.

For fixed $A,C$, the least $p$ is the maximum number of arc-disjoint
paths from $A$ to $C$, by the directed max-flow min-cut theorem. In using
the theorem one may require the other sources to be outside $S$ and the
other sinks to be inside $S$: moving them to those sides cannot increase
the outgoing cut. If $r(A)=r(C)=2$, the bound is two. It suffices to
check sets consisting of one terminal from each pair by monotonicity.
If the pair counts are two and one, the bound is one. Select two terminals
on the side meeting two pairs, and on the other side extend a single
selected terminal to a representative of each pair. Two paths for the
extended test include one incident with the selected terminal. This
yields the required one path. All remaining bounds are nonpositive.

Finally, subtract the two paths of a successful test from the directed
network. Internal balance remains, and the unused two sources and two
sinks are its only imbalances. Decomposing the remaining arcs into paths
and circuits gives a linkage for the complementary choice.
\end{proof}

At a medial vertex not incident with a defect, the two matchings $a,b$
are exactly the two incoming-to-outgoing splittings. They correspond
to ribbon deletion and contraction. Smoothing such a vertex keeps the
four terminal pairs and the original four-defect signature. Thus either
splitting gives a smaller non-pseudo-orientable minor whenever it keeps
all linkage tests in Theorem~\ref{thm:terminal-linkage}. In particular,
in an excluded minor each of the two splittings at every such vertex
must destroy at least one test. This formulation replaces the two-cut
search by finitely many linkage requirements. Section~\ref{sec:global-reduction}
uses a failed test to separate such a network into two parts with
three inputs and three outputs each.

\begin{proposition}[Acyclic networks]\label{prop:acyclic-network}
If a non-pseudo-orientable ribbon graph admits a four-defect colouring
whose directed network is acyclic, then it has a non-pseudo-orientable
ordinary minor with at most ten edges.
\end{proposition}
\begin{proof}
Choose one incoming-to-outgoing matching at every internal vertex. The
network then decomposes into four directed paths, one from each source
to a sink. Acyclicity ensures there are no leftover circuits and that
each internal vertex lies on two distinct paths. Regard these paths as
four tracks and topologically order the internal vertices. At a vertex
on two tracks the selected matching keeps the tracks, and the alternate
matching exchanges them. Any sequence of decisions yields a full
routing. Conversely, two paths for a linkage test can be completed to a
full routing by the complementary-path argument in
Theorem~\ref{thm:terminal-linkage}.

Choose one source from the first pair and keep it fixed. There are then
two starting unordered pairs, each formed by adjoining one member of
the second pair. Their complements give the other starts. For each of
the two starts keep the set of reachable two-track subsets. Initially
each set has size one. At a vertex whose alternate matching transposes
tracks by $\tau$, a reachable set $S$ becomes $S\cup\tau(S)$. If neither
set grows, smooth that vertex using the selected matching. Removing
that choice leaves both sets unchanged, so subsequent updates are
unaffected. Retain only vertices where at least one set grows. There
are six possible two-track subsets per set, so at most ten vertices
are retained. Both tracked starts still reach each eligible sink pair,
and complementation gives all remaining tests.

The final network cannot contain a direct source-to-sink arc with no
internal vertex. A test choosing that source and omitting that sink
would fail. Therefore no smoothing joined two terminal arcs in the
construction, since that would have produced such a permanent direct
arc. A smoothing involving one terminal arc transfers its defective
link along the chosen positive continuation, and a smoothing between
internal vertices uses two positive arcs. These operations are the
$a$- or $b$-operations on the ribbon graph, as can be seen by following
the corresponding flag pairings. They keep the four-defect colouring
and the terminal pairings. Apply Theorem~\ref{thm:terminal-linkage} to
the resulting ordinary minor.
\end{proof}

The acyclicity condition is a genuine restriction. On each of the
five- and six-edge obstruction orbits in Appendix~\ref{app:catalog},
enumerating the two colour choices at every edge square shows that
every minimum-defect network has a directed cycle. The verifier
\texttt{verify-medial-flow.mjs} also checks the defect and linkage
criteria independently on the $1814$ signed pairings through four
edges, including $15156$ four-defect colourings.

\begin{proposition}[Directed loops and digons]\label{prop:positive-digon}
For every four-defect colouring of an excluded minor, the positive
directed network has no loop and no directed digon.
\end{proposition}
\begin{proof}
For a loop at $v$, match its two incidences together and match the two
remaining incidences. This smoothing preserves all full source-to-sink
routings: their passage through $v$ can only connect its remaining input
to its remaining output. If both were terminal arcs, even the original
network would fail a test choosing that source and omitting that sink.
Thus the smoothing preserves the four terminal pairs.

For a directed digon between $v,w$, regard its two vertices as a network
with two external inputs and two external outputs. Every matching of its
two inputs to its two outputs is realizable: the identity uses direct
passage and the exchange uses the two opposite arcs of the digon.
Smooth $v$ by matching each digon incidence to an external incidence.
All four external incidences are now at $w$, where the same two input
to output matchings are possible. External arcs with both ends in the
local network may be treated as outside connections between its ports.
The routing statement remains valid with such arcs. The smoothing removes
one ribbon edge. A defective link may transfer to $w$, but no two
terminal arcs join directly at this smoothing, so the four-defect
network and its pairs are preserved.

Any linkage of two paths extends to a full routing. In the loop and
digon cases, the local matching of such a routing can be implemented
after smoothing, so every test still succeeds. The smaller ribbon graph
therefore has defect number four by Theorem~\ref{thm:terminal-linkage},
contradicting minimality.
\end{proof}

\section{The seven-edge reduction}\label{sec:global-reduction}

A directed network in this section has distinct input and output
terminals of degree one and internal vertices of indegree and outdegree
two. A splitting removes an internal vertex by pairing its incoming
arcs with its outgoing arcs in one of the two ways and joining the
paired arcs end to end. Vertex-free circuits can be discarded.
For input and output subsets of the same size, the corresponding
linkage test asks for arc-disjoint directed paths from the selected
inputs to the selected outputs, with any matching between the two sets.

\begin{lemma}[Networks with three inputs and three outputs]
\label{lem:three-ports}
Every directed network with three inputs and three outputs has a
splitting reduction with at most three internal vertices which preserves
all its linkage tests.
\end{lemma}
\begin{proof}
It suffices to preserve reachability from each input to each output.
Indeed, any linkage can be completed by paths on the remaining arcs:
after removing its paths, every internal vertex is still balanced.
Directed path and circuit decomposition links the complementary
terminal sets. In particular, a test on two inputs and two outputs is
equivalent to reachability between the complementary input and output.
The empty and full tests always hold.

Choose a matching at each vertex and follow its arcs. This decomposes
the network into three directed input-to-output trails and some
circuits. Consider the strongly connected components of the internal
digraph. The three trails visit them in topological order, with each
trail entering a given component at most once. Thus the number $k$ of
entering arcs of any component is at most three and equals its number
of exiting arcs. Here terminal arcs count as entering or exiting arcs.

If $k=0$ the component can be smoothed away, and if $k=1$ its sole
entering arc can be joined to its sole exiting arc by smoothing along
a fixed routing. A component with $k=2$ can be reduced to one vertex
allowing both bijections of its two inputs to its two outputs.
To see this, start with a transition system for that component, giving
two open trails and possibly some directed circuits. If a circuit
meets an open trail at a vertex, exchange the two successors there to
absorb the circuit into that trail. Strong connectivity ensures that
this can be repeated until all arcs are on the two trails. In detail,
as long as there is an unabsorbed circuit, some circuit meets an open
trail by connectivity of the union of all trails and circuits. The two
remaining trails meet at an internal vertex since their union is
connected. Keep one such vertex and fix the transitions at all others.
At the retained vertex, the two allowed matchings give the two
bijections.

First suppose no component has $k=3$. After these reductions the
network consists of three tracks passing through switches in
topological order. Each switch may exchange two tracks or leave them
unchanged. Ignore a switch if it does not enlarge any of the three sets
of tracks reachable by a single path from one of the inputs. There are
at most three effective switches. Starting from three singleton sets,
two distinct transpositions make two sets full and leave the third
equal to the pair in the second transposition. Any subsequent effective
transposition makes that third set full as well. The same conclusion
holds if the sequence stops after zero, one, or two effective switches.
Fixing an ignored switch to the identity matching preserves each
reachable set, hence preserves all the tests.

Now suppose some component has $k=3$. All three original trails pass
through it, so it suffices to preserve all reachabilities from its
three local inputs to its three local outputs. Fix the original
transitions outside this component. It remains to reduce the component
while keeping its internal digraph strongly connected. At a vertex
$z$ with no boundary arc and no loop, write its two outgoing arcs to
$x_1,x_2$ and its incoming arcs from $y_1,y_2$. In the digraph with
$z$ removed, each $x_i$ can reach some $y_j$, and each $y_j$ is
reachable from some $x_i$. A path of length zero is allowed here.
These statements follow by taking simple paths to and from $z$ in the
strongly connected component. The resulting two-by-two reachability
relation has a perfect matching. Choose the complementary splitting
of the two incoming and two outgoing arcs. This connects the two
matched paths cyclically, so the two $x_i$ and the two $y_j$ are in
one strongly connected component. Every other remaining vertex is
reachable from some $x_i$ and can reach some $y_j$, so the whole
remaining internal digraph is strongly connected.

A loop can be smoothed by pairing its incidences together and keeping
the continuation along the other two arcs. An internal vertex with
such a loop in a strongly connected component of order at least two
has no boundary arc. A directed digon can also be reduced to one
vertex without changing the boundary terminals or disrupting strong
connectivity. Smooth one of its vertices by pairing each incidence of
the digon with an incidence outside the digon. This brings the
corresponding external arcs to the other vertex and permits both
matchings at the resulting vertex. Directed reachability among the
remaining internal vertices is preserved. These operations and the
splitting at a vertex without boundary arcs reduce the component to
at most six vertices. If six vertices remain, we may assume there are
no loops or directed digons and that each vertex has exactly one
boundary arc.

Consider a vertex $z$ carrying an input terminal and no output
terminal. In the internal digraph it has one predecessor and two
successors. If one successor can reach the other after deleting $z$,
redirect the arc from the predecessor to the successor that can reach
both. Redirect the input terminal to the other successor. This
splitting preserves strong connectivity: in the graph minus $z$ every
remaining vertex can reach the predecessor and is reachable from one
of the successors. If neither successor reaches the other, their
strong components are the two source components of the graph minus
$z$. We also use the reverse statements at an output vertex.

If six vertices remain, each has one terminal and the three input
vertices each have internal indegree one. For an input vertex where
the splitting above fails, the two source components after its
deletion occupy at most five vertices in total. In the absence of
loops and digons, one of the two components is therefore a singleton.
The only incoming internal arc of that singleton in the original
digraph comes from the deleted vertex, so the singleton is another
input vertex. If the splitting failed at all three input vertices,
each would have an outgoing arc to another input vertex. They would
form a directed triangle, using all their incoming internal arcs.
Strong connectivity then fails. Thus some splitting reduces the
component to five vertices.

If five vertices remain and none is terminal-free, one vertex $m$
carries both an input and an output terminal. The other vertices
are two input vertices and two output vertices. If the input
splitting fails at both input vertices, the same singleton argument
shows that each has an outgoing arc to a vertex of internal
indegree one. These vertices are the two inputs and $m$. Loops and
digons are absent, and $m$ has indegree one. Thus, naming the
input vertices suitably, there is a path $a_1\to a_2\to m$.
If the reverse splitting also fails at both output vertices,
there is a path $m\to b_1\to b_2$. The remaining three arcs leave
$a_1,a_2,b_2$ and enter $a_1,b_1,b_2$, one each. The arc into
$a_1$ comes from $b_2$, since the two alternatives would form a
loop or a digon. Hence the two arcs from $a_1,a_2$ enter
$b_1,b_2$ in some order. After deleting $m$ the internal digraph is
still strongly connected: $b_1\to b_2\to a_1\to a_2$ is a path
and its final vertex reaches either $b_1$ or $b_2$, with the other
arc from $a_1$ reaching the other output vertex. We may split $m$,
sending its input terminal to $b_1$ and its output terminal to
$a_2$. The internal digraph on four vertices remains strongly
connected.

With four vertices and no terminal-free vertex, two vertices carry
both types of terminal. The remaining input vertex $a$ has
internal degrees $(1,2)$, and the output vertex $b$ has internal
degrees $(2,1)$, in the order indegree, outdegree. Each mixed vertex
has internal degrees $(1,1)$. Strong connectivity therefore gives
one directed path from $b$ to $a$ and two from $a$ to $b$, with
pairwise disjoint interiors. Indeed, following the sole outgoing arc
from $b$ must lead to $a$, and following each outgoing arc from
$a$ must lead to $b$. These three paths account for the internal
arcs by the degree constraints. If a mixed vertex lies on an
$a$-to-$b$ path, deleting it leaves a directed cycle consisting of
the other forward path and the return path. This cycle contains
all remaining vertices: if the other mixed vertex were on the same
forward path, the other forward path and the return path would
form a digon. Split the deleted vertex by transferring its input
and output terminals to its successor and predecessor, respectively.
If both mixed vertices lie on the return path, the two forward
arcs are parallel. Split $a$ by sending its input terminal down
one of these arcs and the arc of the return path down the other.
The internal digraph left by this operation is a directed triangle.

At every stage a loop, a digon, or a vertex without a boundary arc
can also be removed by the preceding reductions. Thus the process
reaches at most three internal vertices while preserving strong
connectivity and hence all local input-to-output reachabilities.
\end{proof}

\begin{remark}
The three-vertex bound in Lemma~\ref{lem:three-ports} is sharp.
A directed triangle with an input and an output at each vertex has
all nine input-to-output reachabilities. A network with two internal
vertices and three inputs has only one arc between internal vertices,
counting loops as internal arcs. Such a network cannot have all nine
reachabilities: with one arc between distinct vertices, there is
an input at the head and an output at the tail of that arc, and
the input cannot reach that output. A loop instead leaves the two
internal vertices disconnected. Any direct terminal-to-terminal arc
already precludes all nine reachabilities.
\end{remark}

\begin{theorem}[Seven-edge reduction]\label{thm:seven-global}
Every non-pseudo-orientable ribbon graph has a non-pseudo-orientable
ordinary ribbon-graph minor with at most seven edges.
\end{theorem}
\begin{proof}
Take an ordinary minor-minimal counterexample to pseudo-orientability.
The disconnected case is covered by Proposition~\ref{prop:disconnected}.
In the connected case pass to an excluded bouquet representative
$B(w,t)$ by Corollary~\ref{cor:bouquet}. It suffices to rule out
$|E(B)|>7$, since partial duality preserves the number of edges.

Choose an edge $e$ with nonconsecutive occurrences in $w$.
Such an edge exists. If every edge had consecutive occurrences, the
word would be a cyclic sequence of adjacent equal pairs. With at most
two twisted pairs it would have a certificate. With at least three
twisted pairs it would contain the three-edge deletion minor $U$.
Both possibilities contradict the choice of $B$ with more than seven
edges.

By Lemma~\ref{lem:critical}, the bouquet with
just the twist of $e$ changed is pseudo-orientable. Choose a permitted
flag colouring of that bouquet with at most two defects. Complement the
two flags at either one of the two occurrences of $e$ to obtain a
permitted flag colouring for $B$, as in Corollary~\ref{cor:four-defects}.
The four gaps incident with the flags of $e$ are distinct. The colouring of the
twist-changed bouquet must have exactly two defects and none may
touch either occurrence of $e$. Otherwise, choosing an occurrence
incident with a defect would give at most two defects in $B$ after
complementing, which is impossible. Complementing at one occurrence
now gives four defects, exactly two incident with $e$. They are one
$00$ pair and one $11$ pair, since the two flags at an occurrence have
opposite bits.

Form the directed network $D$ of Theorem~\ref{thm:terminal-linkage}.
At the vertex for $e$, the incoming arcs are $s\to e$ and $u\to e$,
and the outgoing arcs are $e\to t_0$ and $e\to v$, where $s$ is a
source terminal and $t_0$ is a sink terminal. Both $u$ and $v$ are
internal vertices other than $e$, since the two ends of $e$ are
nonconsecutive.
The two matchings at $e$ respectively create the direct arc $s\to t_0$
or the two arcs $s\to v$ and $u\to t_0$. Denote the network from the
second splitting by $D'$.

The second splitting transfers the two defects along their positive
continuations and retains the four terminal pairs. If $D'$ passed all
the tests of Theorem~\ref{thm:terminal-linkage}, it would give a proper
non-pseudo-orientable ordinary minor of $B$. Thus some test fails.
In any test where exactly one of $s,t_0$ is selected, extend a
successful linkage of $D$ to a full routing by its complementary
paths. The full routing cannot connect $s$ directly to $t_0$, so it
uses the second matching and realizes the test in $D'$. Accordingly
a failed test selects both $s,t_0$ or neither. By complementing it,
if necessary, assume it selects both.

Choose a failing cut in $D'$ with at most one outgoing arc. It contains
exactly the selected sources and exactly the unselected sinks, by the
terminal placement argument in Theorem~\ref{thm:terminal-linkage}.
Let $S$ be its internal vertices, $i=\mathbf 1_{u\in S}$ and
$j=\mathbf 1_{v\in S}$. The two new arcs $s\to v,u\to t_0$ contribute
$1-j+i$ to its outgoing size. Restoring $e$ and putting it on its
better side changes that contribution to $\min(1+i,2-j)$. The
increase is $\min(j,1-i)$. Since every cut for this test in $D$
has at least two outgoing arcs, the original failing cut in $D'$ has
exactly one outgoing arc and we have $i=0$, $j=1$. Balance inside
$D'$ and the two sources and two sinks on each side imply that it has
exactly one incoming arc as well.

In $D$, remove $e$ from consideration and partition the other internal
vertices into $S$ and its complement. There is precisely one internal
arc each way between these sets. The part on $S$ has one input from
another source, one input from the other part and one from $e$.
It has two outputs to sinks and one to the other part. The part on the
complement has two inputs from sources and one from the part on $S$.
It has one output to a sink, one to that part and one to $e$.
Each part, with its incident arcs cut into labelled ports, is therefore
a network with three inputs and three outputs.

Compress each part by Lemma~\ref{lem:three-ports}, leaving $e$
untouched. All the global tests in $D$ are preserved. Indeed, restrict
the two paths for any test to each part and record the input and output
subsets they use there. Directed circuits can be ignored. Replacing
the paths within the part by any linkage on the same port subsets
preserves balance at the joined ports. After the replacement, path
and circuit decomposition yields the two required global paths.
In particular the final network cannot contain a direct arc from a
source terminal to a sink terminal. Such an arc would force those
two terminals to be matched in every full routing and would fail a
test selecting its source and omitting its sink. A direct terminal
arc, once formed, persists under subsequent splittings. Thus no step
joined two defective links. Each step is a ribbon deletion or
contraction at its edge square, and any single incident defective link
paired with a positive link transfers along that link. This follows
by following the $a$- or $b$-matching and bypassing the two joined
flags. Consequently the final directed network is the four-defect
network of an ordinary ribbon minor of $B$.

The minor remains non-pseudo-orientable by
Theorem~\ref{thm:terminal-linkage} and has at most $1+3+3=7$ edges.
This is a proper minor of the assumed larger excluded bouquet, a
contradiction.
\end{proof}

\section{Exact enumeration}\label{sec:enumeration}
Write
\begin{align*}
 B_3&=B(112233,\{1,2,3\}),\\
 B_5&=B(1231425345,\{1,3,5\}),\\
 B_6&=B(123145246356,\{2,3,5\}),
\end{align*}
where the set in the second argument specifies exactly the twisted edges;
all other edges are untwisted. In particular, $B_3=U$.
Define
\begin{equation}\label{eq:obstruction-representatives}
 \mathcal R=\{N\sqcup N,B_3,B_5,B_6\},\qquad
 \Ob_{\mathrm{small}}=\bigcup_{R\in\mathcal R}\PD(R).
\end{equation}
The words retain the indicated cyclic order; their intersection graphs
alone are not a specification of these ribbon graphs.

\begin{theorem}[Computer-assisted classification through seven edges]
\label{thm:bounded}
The minimal excluded minors for pseudo-orientability having at most seven
edges are exactly the members of $\Ob_{\mathrm{small}}$, up to isomorphism.
Consequently, for every ribbon graph $G$ with at most seven edges,
\[
 G\in\PO\quad\Longleftrightarrow\quad
 G\text{ has no ribbon-graph minor in }\Ob_{\mathrm{small}}.
\]
There is one connected partial-dual obstruction orbit in each of edge
counts $3,5,6$, and none in edge counts $1,2,4,7$.
\end{theorem}

The finite search counts endpoint pairings, the signed words satisfying
Lemma~\ref{lem:critical}, and their signed isomorphism types. The last
column counts the partial-dual orbits of the minimal bouquets.
\begin{center}\small
\begin{tabular}{rrrrrr}
\toprule
$n$&Pairings&Passing words&Passing types&Minimal types&Minimal orbits\\
\midrule
1&1&0&0&0&0\\
2&3&0&0&0&0\\
3&15&5&2&1&1\\
4&105&18&3&0&0\\
5&945&142&13&3&1\\
6&10395&280&17&3&1\\
7&135135&548&29&0&0\\
\bottomrule
\end{tabular}\end{center}

One canonical bouquet representative of each retained connected orbit is:
\begin{center}
\begin{tabular}{clcc}
\toprule
Representative&Cyclic word&Twisted labels&Bouquet types in orbit\\
\midrule
$B_3$&$112233$&$\{1,2,3\}$&1\\
$B_5$&$1231425345$&$\{1,3,5\}$&3\\
$B_6$&$123145246356$&$\{2,3,5\}$&3\\
\bottomrule
\end{tabular}\end{center}
The last column counts only bouquet isomorphism types, not all ribbon
graphs in the partial-dual orbit. The five-edge orbit also contains the
all-twisted five-cycle bouquet of Ding and Kim~\cite[Section 5]{DK}.

\begin{figure}[ht]
\centering
\begin{tikzpicture}[every node/.style={font=\scriptsize}]
\begin{scope}[xshift=0cm]
\draw[black!55] (0,0) circle (1.65);
\fill (90:1.65) circle(1.3pt);\node at (90:1.85) {$1$};
\fill (54:1.65) circle(1.3pt);\node at (54:1.85) {$2$};
\fill (18:1.65) circle(1.3pt);\node at (18:1.85) {$3$};
\fill (-18:1.65) circle(1.3pt);\node at (-18:1.85) {$1$};
\fill (-54:1.65) circle(1.3pt);\node at (-54:1.85) {$4$};
\fill (-90:1.65) circle(1.3pt);\node at (-90:1.85) {$2$};
\fill (-126:1.65) circle(1.3pt);\node at (-126:1.85) {$5$};
\fill (-162:1.65) circle(1.3pt);\node at (-162:1.85) {$3$};
\fill (-198:1.65) circle(1.3pt);\node at (-198:1.85) {$4$};
\fill (-234:1.65) circle(1.3pt);\node at (-234:1.85) {$5$};
\draw[red!75!black,dashed,thick] (90:1.65)--(-18:1.65);
\draw[black!75] (54:1.65)--(-90:1.65);
\draw[red!75!black,dashed,thick] (18:1.65)--(-162:1.65);
\draw[black!75] (-54:1.65)--(-198:1.65);
\draw[red!75!black,dashed,thick] (-126:1.65)--(-234:1.65);
\node at (0,-2.2) {$B_5$};\end{scope}
\begin{scope}[xshift=6.4cm]
\draw[black!55] (0,0) circle (1.65);
\fill (90:1.65) circle(1.3pt);\node at (90:1.85) {$1$};
\fill (60:1.65) circle(1.3pt);\node at (60:1.85) {$2$};
\fill (30:1.65) circle(1.3pt);\node at (30:1.85) {$3$};
\fill (0:1.65) circle(1.3pt);\node at (0:1.85) {$1$};
\fill (-30:1.65) circle(1.3pt);\node at (-30:1.85) {$4$};
\fill (-60:1.65) circle(1.3pt);\node at (-60:1.85) {$5$};
\fill (-90:1.65) circle(1.3pt);\node at (-90:1.85) {$2$};
\fill (-120:1.65) circle(1.3pt);\node at (-120:1.85) {$4$};
\fill (-150:1.65) circle(1.3pt);\node at (-150:1.85) {$6$};
\fill (-180:1.65) circle(1.3pt);\node at (-180:1.85) {$3$};
\fill (-210:1.65) circle(1.3pt);\node at (-210:1.85) {$5$};
\fill (-240:1.65) circle(1.3pt);\node at (-240:1.85) {$6$};
\draw[black!75] (90:1.65)--(0:1.65);
\draw[red!75!black,dashed,thick] (60:1.65)--(-90:1.65);
\draw[red!75!black,dashed,thick] (30:1.65)--(-180:1.65);
\draw[black!75] (-30:1.65)--(-120:1.65);
\draw[red!75!black,dashed,thick] (-60:1.65)--(-210:1.65);
\draw[black!75] (-150:1.65)--(-240:1.65);
\node at (0,-2.2) {$B_6$};\end{scope}
\end{tikzpicture}
\caption{Signed chord diagrams of the five- and six-edge obstruction
representatives. Dashed red chords are twisted; solid chords are untwisted.}
\end{figure}
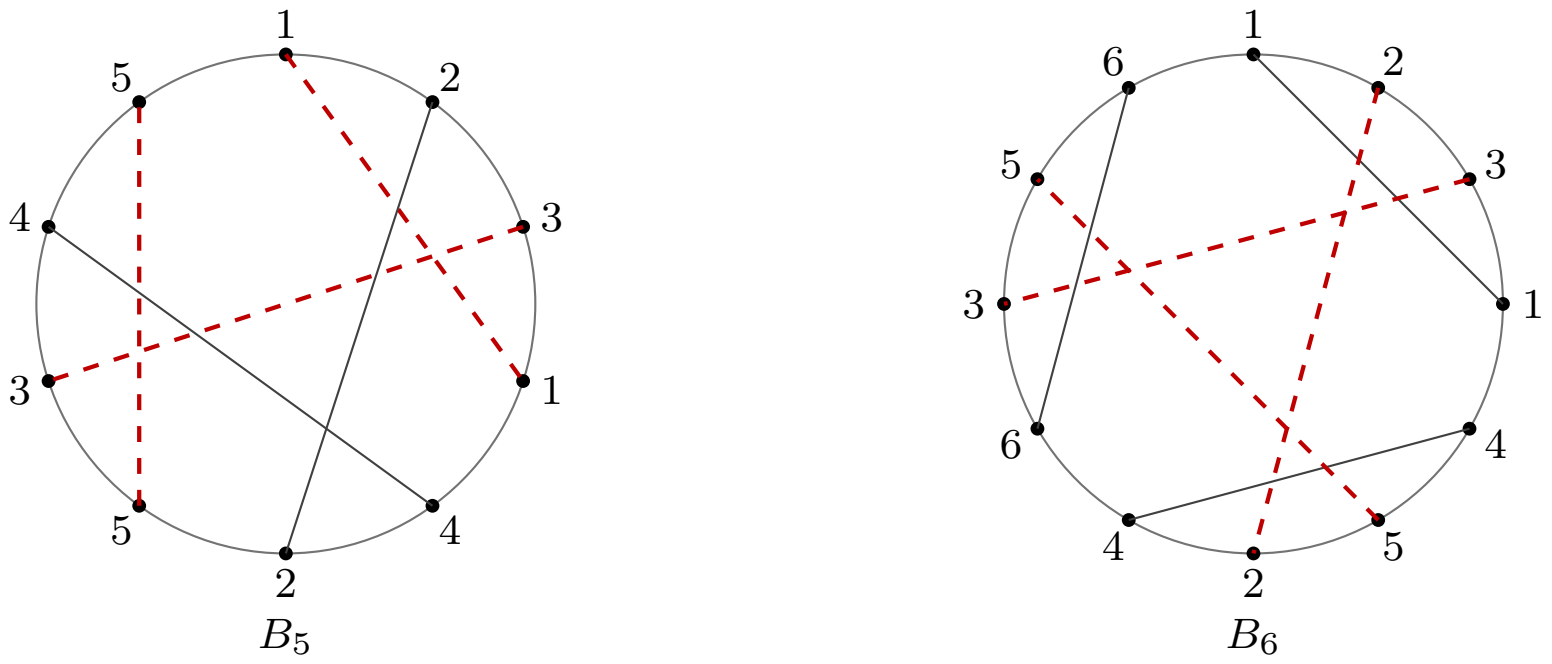

\begin{proof}[Proof of Theorem~\ref{thm:bounded}]
Every connected excluded minor has a bouquet partial dual by
Corollary~\ref{cor:bouquet}. For each $n\leq7$, enumerate all
$(2n-1)!!$ pairings of $2n$ cyclically ordered positions. The candidate
twisting vectors for a pairing $w$ are exactly
\[
 (\F^n\setminus D(w))\cap\bigcap_{i=1}^n(D(w)+\ee_i),
\]
by Lemma~\ref{lem:critical}. The search constructs the bit set of
$D(w)$ directly from prefix differences and intersects its coordinate
translates. It merges signed words up to rotation, reversal, and
relabelling, then tests every one-edge contraction of each candidate
with the flag criterion of Proposition~\ref{prop:R}. The survivors
are precisely the excluded bouquets. Testing only one-edge minors
suffices by minor closure.

For each surviving bouquet, enumerate all its partial duals and identify
ordinary ribbon-graph isomorphism types on the coloured flag graph.
This gives the three connected orbits and, with the unique disconnected
obstruction from Proposition~\ref{prop:disconnected}, the seventeen
types in Appendix~\ref{app:catalog}.
\end{proof}

The program \texttt{run-critical.mjs} reproduces the filtered search
through seven edges. The older exhaustive signed-word enumeration in
\texttt{run.mjs} independently gives the same orbits. The checks in
\texttt{check.mjs} compare the bit-set filter with direct prefix sets
on all $146599$ pairings under consideration. They also verify
orientability, partial duality, and the one-edge deletion certificates
in every partial-dual state of the retained representatives. The
identity for transporting minors in Lemma~\ref{lem:transport} makes
these deletion checks cover contractions as well.

\begin{theorem}[Excluded minors up to partial duality]
\label{thm:global-classification}
The set $\mathcal R$ in \eqref{eq:obstruction-representatives} consists of one
representative from each partial-dual orbit of excluded minors
for $\PO$.
Equivalently, a ribbon graph $G$ is pseudo-orientable if and only if
no ordinary ribbon-graph minor of $G$ is partial-dual equivalent to
a member of $\mathcal R$.
\end{theorem}
\begin{proof}
Theorem~\ref{thm:seven-global} bounds the size of every excluded minor
by seven edges. Theorem~\ref{thm:bounded} identifies the excluded minors
through that bound as the members of the four orbits represented by
$\mathcal R$. These orbits are distinct because their representatives
have different edge counts. The minor characterization follows from
minor closure and the existence of an excluded minor in every graph
outside $\PO$.
\end{proof}

\begin{corollary}[Excluded minors up to isomorphism]
\label{cor:ordinary-classification}
There are seventeen excluded minors for $\PO$ up to ordinary
ribbon-graph isomorphism. The orbits of $N\sqcup N$, $B_3$, $B_5$ and
$B_6$ contain respectively $1$, $1$, $4$ and $11$ isomorphism types.
They are listed in Appendix~\ref{app:catalog}.
\end{corollary}
\begin{proof}
Expand the four partial-dual orbits of
Theorem~\ref{thm:global-classification}. The flag-isomorphism
computation in Section~\ref{sec:enumeration} gives the stated orbit
sizes.
\end{proof}

\section*{Acknowledgements}

This work was supported by the NSFC (grant no.~12471326). The author
used ChatGPT to assist with language polishing and coding for numerical
experiments and takes full responsibility for the mathematical proofs,
derivations, and conclusions.

\section*{Data availability statement}

The ancillary files accompanying this manuscript include the
enumeration and verification programs, the signed double-occurrence
words for the bouquet representatives, a machine-readable catalog of
all seventeen excluded minors, and the one-edge deletion certificates
used to verify minimality. The accompanying \texttt{README.md}
describes the files and gives commands for reproducing the enumeration
and checking the certificates.

\clearpage
\appendix
\section{The seventeen ordinary excluded minors}
\label{app:catalog}
The following table lists the ordinary ribbon-graph isomorphism types
in the four partial-dual orbits of
Theorem~\ref{thm:global-classification}, as counted in
Corollary~\ref{cor:ordinary-classification}. Each row was checked to be outside
$\PO$ with all one-edge deletions and contractions in $\PO$.

A parenthesized word records the edge ends at one vertex. The rotation
column lists all vertices, and the last column specifies the twisted
bands relative to those displayed vertex orientations. For non-loop edges
the twisting data are relative to the chosen vertex orientations. The
flags reconstructed from these signed rotations were checked to be
isomorphic to the enumerated flags. All edge labels in this table start
at one.
\begin{longtable}{rrrp{78mm}l}
\toprule
ID&Edges&Vertices&Vertex rotations&Twisted labels\\
\midrule\endhead
1&2&2&$(11),(22)$&$\{1,2\}$\\
2&3&1&$(112233)$&$\{1,2,3\}$\\
3&5&1&$(1231425345)$&$\{1,3,5\}$\\
4&5&1&$(1321425345)$&$\{1,2,5\}$\\
5&5&2&$(125345),(2413)$&$\{2,4,5\}$\\
6&5&1&$(1253243145)$&$\{1,2,3,4,5\}$\\
7&6&1&$(123145246356)$&$\{2,3,5\}$\\
8&6&2&$(145246356),(132)$&$\{1,5\}$\\
9&6&1&$(125413246356)$&$\{1,2,4\}$\\
10&6&1&$(145213246356)$&$\{1,5\}$\\
11&6&2&$(12541356),(2463)$&$\{1,2,4\}$\\
12&6&2&$(14521356),(2463)$&$\{1,5\}$\\
13&6&3&$(146356),(132),(425)$&$\{1,2,4\}$\\
14&6&2&$(146356),(132452)$&$\{1,5\}$\\
15&6&2&$(123641356),(425)$&$\{1,3,6\}$\\
16&6&3&$(1256),(2463),(3541)$&$\{1,2,4\}$\\
17&6&4&$(146),(132),(425),(653)$&$\{1,2,3,4,5,6\}$\\
\bottomrule\end{longtable}
Isomorphism was tested on the three-coloured flag graph. For each possible
root flag in a connected component, a breadth-first traversal in the fixed
colour order $a,b,c$ determines its full rooted adjacency code. Taking the
least code over roots, sorting component codes and recording isolated
discs gives an exact invariant of ribbon-graph isomorphism. Thus this
comparison permits independent reversal of vertex-disc orientations,
rather than comparing signed rotations as literal words.

\end{document}